\documentclass[a4paper]{article}
\usepackage[T1]{fontenc}
\usepackage{lmodern}
\usepackage{amsmath,amsthm,amssymb}
\usepackage{mathtools}
\usepackage{mleftright}
\mleftright
\usepackage{microtype}

\usepackage{thmtools, thm-restate}

\usepackage{hyperref}
\hypersetup{
 pdfstartview=FitH,
 colorlinks=true,
 linkcolor=blue,
 citecolor=blue,
 urlcolor=blue}
\usepackage{cleveref}
\crefname{equation}{}{}

\newcommand\blfootnote[1]{
  \begingroup
  \renewcommand\thefootnote{}\footnote{#1}
  \addtocounter{footnote}{-1}
  \endgroup
}

\newtheorem{theorem}{Theorem}
\newtheorem{lemma}[theorem]{Lemma}
\newtheorem{problem}[theorem]{Problem}
\newtheorem{corollary}[theorem]{Corollary}

\newtheorem{proposition}[theorem]{Proposition}

\newtheorem*{theorem*}{Theorem}
\theoremstyle{remark}
\newtheorem*{remark*}{Remark}
\newtheorem{remark}[theorem]{Remark}

\DeclareMathOperator{\ec}{ec}
\DeclareMathOperator{\supp}{supp}
\DeclarePairedDelimiter{\floor}{\lfloor}{\rfloor}
\DeclarePairedDelimiter{\ceil}{\lceil}{\rceil}
\newcommand{\eps}{\varepsilon}
\newcommand\diff{\mathop{}\!\mathrm{d}}

\title{Exact hyperplane covers using $O(2^n/n^2)$ hyperplanes}

\author{Tom Johnston\thanks{School of Mathematics, University of Bristol, Bristol, BS8\thinspace1UG, UK and Heilbronn Institute for Mathematical Research, Bristol, UK.}}

\begin{document}

\maketitle

\begin{abstract}

We say a family of hyperplanes is an exact cover of $S \subseteq \{0,1\}^n$ if $S$ is precisely the set of points from $\{0,1\}^n$ lying on at least one of the hyperplanes.
A famous result of Alon and F\"uredi shows that an exact cover of $\{0,1\}^n \setminus \{0\}$ requires at least $n$ hyperplanes, and F\"uredi later asked how many hyperplanes may be necessary to exactly cover an arbitrary subset of $\{0,1\}^n$.
We show that $O(2^n/n^2)$ hyperplanes always suffice, matching the $\Omega(2^n/n^2)$ lower bound shown by Aaronson, Groenland, Grzesik, Johnston and Kielak in 2021.

   \blfootnote{Email address: \href{mailto:tom.johnston@bristol.ac.uk}{\nolinkurl{tom.johnston@bristol.ac.uk}}.
    }
\end{abstract}

\section{Introduction}
Let $n \geq 1$.
Given a non-zero vector $a = (a_1, \dots, a_n) \in \mathbb{R}^n$ and a scalar $b \in \mathbb{R}$, the \emph{hyperplane} $H(a;b)$ in $\mathbb{R}^n$ is the set of points $x \in \mathbb{R}^n$ which satisfy
\[\sum_{i=1}^n a_i x_i = b.\]
It is easy to see that only two hyperplanes are needed to cover all of the points of $\{0,1\}^n$, but what if we want to cover some of the points while avoiding the rest?
The case of covering all but one point arose in work of
Komj\'ath~\cite{komjath1994partitions} on countable colourings of vector spaces over $\mathbb{Q}$.
As part of their work, they needed to show that the number of hyperplanes required to cover exactly $2^n - 1$ points grows with $n$, and they proved that at least $\log_2(n) - 2\log_2\log_2(n)$ hyperplanes are needed when $n \geq 2$. 
Alon and F\"uredi~\cite{alon1993covering} later showed that the minimum number of hyperplanes in an exact cover of $\{0,1\}^n \setminus \{0\}$ is exactly $n$, but how many more could be needed in the worst case?
This question was posed by F\"uredi at a 2016 conference celebrating Noga Alon's 60th birthday \cite{furedi2016}, and later investigated by Aaronson, Groenland, Grzesik, Johnston and Kielak in 2021 \cite{aaronson2021exact}.

Formally, given a set $S \subseteq \{0,1\}^n$, an \emph{exact cover} of $S$ is a family of hyperplanes such that every point in $S$ lies on at least one of the hyperplanes while none of the points in $\{0,1\}^n \setminus S$ lie on any of the hyperplanes.
Following \cite{aaronson2021exact}, we call a non-empty set of points $B \subseteq \{0,1\}^n$ an \emph{intersection pattern} if there is a hyperplane $H$ such that $H \cap \{0,1\}^n = B$, so an exact cover of a set $S$ is equivalent to a family of intersection patterns whose union is exactly $S$.
The \emph{exact cover number} of a set $S$, denoted $\ec(S)$, is the minimum number of hyperplanes in an exact cover of $S$, and we denote the maximum over all subsets of $\{0,1\}^n$ by $\ec(n)$.
In this language, the result of Alon and F\"uredi shows that $\ec(\{0,1\}^n \setminus \{0\}) = n$, so $\ec(n) \geq n$.
However, this is far from the worst case, as shown by the following theorem of Aaronson, Groenland, Grzesik, Johnston and Kielak \cite{aaronson2021exact}.

\begin{theorem}[{\cite[Theorem 2]{aaronson2021exact}}]
    For any positive integer $n$, we have
    \[2^{n-2}/n^2 \leq \ec(n) \leq 2^{n+1}/n.\]
\end{theorem}

\begin{remark}
    The paper \cite{aaronson2021exact} also notes a simple counting argument, due to Noga Alon, which improves the lower bound to $2^n/n^2$. Neither of these results give an explicit construction of a hard set, and the best known lower bound for an explicit construction, due to Diamond and Yehudayoff~\cite{diamond2022explicit}, is only of the form $2^{\Omega(n)}$.
\end{remark}

Our main result improves this upper bound to within a constant factor of the lower bound.

\begin{restatable}{theorem}{upper}
    \label{thm:upper}
    For all $n \geq 3000$, we have
    \[\ec(n) \leq 2000 \cdot \frac{2^n}{n^2}.\]
\end{restatable}

\begin{corollary}
    We have that $\ec(n) = \Theta(2^n/n^2)$.
\end{corollary}

We remark that we have not optimised the constant in \Cref{thm:upper}, instead focusing on a simple proof of the asymptotic growth rate.
It would be interesting to determine the growth rate up to a $(1+o(1))$ factor.

\begin{problem}
    Is there a $c > 0$ such that $\ec(n) = (c+ o(1))2^n/n^2$? If so, does $c = 1$?
\end{problem}

To prove \Cref{thm:upper}, we greedily find a large intersection pattern contained in the target set, remove its points from the target set, and repeat until fewer than $2^n/n^2$ points remain, at which point we can simply cover the remaining points with their own hyperplanes.
The following theorem shows that we can find sufficiently large intersection patterns in any large set.

\begin{restatable}{theorem}{contain}
    \label{thm:contain}
    Let $n \geq 145$ be an integer and let $L$ be a real number with $1 \leq L \leq n/128$. If $T \subseteq \{0,1\}^n$ satisfies $|T| \geq 2^{n-L}$, then $T$ contains an intersection pattern $A$ with 
    \[|A| \geq \frac{n^2}{1000 L}.\]
\end{restatable}

Unsurprisingly, the size of the largest intersection pattern we can guarantee depends on the size of the host set, but it is not hard to see that the theorem above should be sufficient:
it takes roughly $1000 L /n^2 \cdot 2^{n-L}$ hyperplanes to cover half a set of size $2^{n-L+1}$, and so, by repeatedly halving the set until there is a negligible number of points remaining, we get an approximate upper bound of $1000\cdot 2^n/n^2 \cdot \sum_{L=1}^\infty L 2^{-L} = 2000 \cdot 2^n/n^2$.
We give a formal proof in \Cref{sec:proofs}.

Since it does the majority of the work,  let us sketch the proof of \Cref{thm:contain}.
We first show that even a subset of the cube of size $2^{n/2}$ contains an intersection pattern of size around $n/10$.
To do this, we define a ``canopy'' as a set of points in which each point has a ``private coordinate'' where it has a 1 and every other point in the canopy has a 0. These can be found by applying the Sauer--Shelah lemma.
Given a canopy, we can write down a hyperplane which intersects the hypercube exactly on this canopy by first picking the coefficients for the non-private coordinates and then picking the coefficients of the private coordinates to force each point to be on the hyperplane. 

Armed with these facts, we split the cube $\{0,1\}^n$ into two parts as $\{0,1\}^{n/2} \times \{0,1\}^{n/2}$.
It is not hard to see that if we can find intersection patterns $A$ and $B$ in the two copies of $\{0,1\}^{n/2}$, then we can find a hyperplane which intersects the cube precisely on $A \times B$.
If we could guarantee large sets $U, W \subseteq \{0,1\}^{n/2}$ such that $U \times W \subseteq T$, then we could look for a large canopy in $U$ and a large canopy in $W$, and we would be done.
However, this is immediately ruled out by taking $T$ to be a random set.
Instead we note that, even if we could do this, we would only use about $n/20$ points from $U$, and it suffices to find a large set $U$ such that any small subset of $U$ has lots of common extensions we can use to form $W$.
Such a set can be found by dependent random choice, although the notion of a small subset must depend on the density of $T$.
Given such a set $U$, we can then find a canopy in $U$ with around $n/(32L)$ points, which has at least $2^{n/4}$ common extensions $W$ by our choice of $U$, and then find a canopy in $W$ with around $n/20$ points.
The final intersection pattern is the product of these two canopies.

We remark that the dependence on $n$ and $L$ in \Cref{thm:contain} is optimal up to the constant factor.
Indeed, the probability that a uniformly random subset of $\{0,1\}^n$ of size $2^{n -L}$ contains a particular set of $k$ points is $\prod_{i=0}^{k-1} (2^{n-L}-i) / (2^n - i) \leq 2^{-kL}$, and there are at most $2^{n^2}$ possible intersection patterns (see \cite[Lemma 9]{aaronson2021exact}), so the probability that the random set contains any of the intersection patterns with more than $n^2/L$ points is less than 1.
Hence, there is some subset of points of size $2^{n-L}$ which contains no intersection pattern with more than $n^2/L$ points.
This gives the following result.

\begin{proposition}
    \label{prop:converse}
    Let $n$ be a positive integer, and let $L > 0$ be such that $2^{n-L}$ is an integer.
    Then there is a set $T \subseteq \{0,1\}^n$ with $|T| = 2^{n-L}$ such that every intersection pattern $A$ contained in $T$ satisfies
    \[|A| \leq \frac{n^2}{L}.\]
\end{proposition}

\paragraph{Use of AI.}
The main result in this paper was originally proven almost entirely by an LLM.
The author has since simplified the proof (with the help of an LLM), including changing the construction.
In particular, while the LLM-generated proof also uses the notion of a canopy, it first finds vectors $v_1, \dots, v_k$ with disjoint supports for which there is a large set of points $T'$ such that $T' \oplus \sum_{i=1}^k \eps_i v_i \subseteq T$ for every choice of $\eps_1, \dots, \eps_k \in \{0,1\}$.
The number of vectors $k$ is such that $2^{k} = \Theta(n/L)$, and the vectors are chosen so that their disjoint supports together cover at most $n/8$ coordinates.
By splitting into at most $2^{n/8}$ groups based on the values taken on these coordinates, one can find a large subset of the form
\[U \times \left\{ v_0 \oplus \sum_{i=1}^k \eps_i v_i : \eps_1, \dots, \eps_k \in \{0,1\}\right\} \subseteq T\]
and then find a large canopy in $U$.
To find the vectors $v_1, \dots, v_k$ one chooses a vector $v_i$ such that $T' \cap (T' \oplus v_i)$ is large and then passes to this set before finding $v_{i+1}$.
This method is closely related to the proofs given by Graham \cite{graham1981rudiments} and Graham, Rothschild and Spencer \cite{graham1990ramsey} (see also \cite{gunderson1998extremal}) of Szemer\'edi's cube lemma (but not Szemer\'edi's original proof in \cite{szemeredi1969sets}). 
There are, however, some differences such as forcing each $v_i$ to be supported on a fixed set of coordinates of size around $2^iL$.
The final intersection pattern is the product of the canopy with the cube structure, the latter of which is itself an intersection pattern since the supports are disjoint (and it is not the entire cube).
Both versions of the proof have been formalised in Lean \cite{lean} by an LLM, and the main theorem (\Cref{thm:upper}) has been checked against the author's hand-written Lean statements using \texttt{lake comparator}.

\section{Preliminaries}

Let $X$ be a set, and let $\mathcal{F} \subseteq \mathcal{P}(X)$ be a collection of subsets of $X$. We say that $\mathcal{F}$ \emph{shatters} a set $Y \subseteq X$ if each of the $2^{|Y|}$ possible subsets of $Y$ is the intersection of $Y$ with some set from $\mathcal{F}$, i.e.\
\[\{F \cap Y : F \in \mathcal{F}\} = \mathcal{P}(Y).\]
The size of the largest set shattered by a family $\mathcal{F}$ is called the \emph{VC-dimension} of $\mathcal{F}$, named after Vapnik and Chervonenkis, who introduced the concept in \cite{vapnik2015uniform}.

We will need the following result, often called the Sauer--Shelah lemma, which bounds the maximum size of a family with VC-dimension at most $d$.
A slightly weaker version was shown by Vapnik and Chervonenkis in \cite{vapnik2015uniform}, before the tight bound below was shown independently by Sauer \cite{sauer1972density} and by Shelah and Perles (see \cite{shelah1972combinatorial}).

\begin{lemma}[{\cite{sauer1972density,shelah1972combinatorial}}]
\label{lem:sauer}
If $\mathcal{F} \subseteq \mathcal{P}([n])$  has VC-dimension at most $d$, then
\[|\mathcal{F}| \leq \binom{n}{0} + \binom{n}{1} + \dotsb + \binom{n}{d}.\]
\end{lemma}

We will also need the following result to find a large subset of $\{0,1\}^{n/2}$ such that all small subsets have many common extensions.
The lemma is a straightforward application of the method of dependent random choice, and we refer the reader to \cite{fox2011dependent} for background. 
The form that is most convenient for our purposes is the following from Luan, Tang, Wang and Yang \cite{luan2023balanced}, although the proof closely mirrors the version for general graphs in \cite{fox2011dependent}.
We remark that the proof in \cite{luan2023balanced} does not use the fact that $m$ ($a$ in \cite{luan2023balanced}) and $c$ are integers, and we allow them to be real numbers for simplicity later on.

\begin{lemma}[{\cite[Lemma A.1]{luan2023balanced}}]
    \label{lem:drc}
    Given integers $t,r \geq 1$ and constants $m, c, \alpha > 0$, let $G = (V_1, V_2, E)$ be a bipartite graph such that $|E|  \geq \alpha \cdot |V_1| \cdot |V_2|$. If it holds that
    \[\alpha^t |V_1| - \binom{|V_1|}{r} \left(\frac{c}{|V_2|}\right)^t \geq m,\]
    then there exists a set $U \subseteq V_1$ of size at least $m$ such that every $r$-subset of $U$ has at least $c$ common neighbours in $V_2$.
\end{lemma}

Finally, we need the fact that the product of two intersection patterns from $\{0,1\}^{n_1}$ and $\{0,1\}^{n_2}$ is itself an intersection pattern from $\{0,1\}^{n_1+n_2}$. 

\begin{lemma}
    \label{lem:product}
    Suppose that $A \subseteq \{0,1\}^{n_1}$ and $B \subseteq \{0,1\}^{n_2}$ are intersection patterns, and let $n = n_1 + n_2$.
    Then $A \times B \subseteq \{0,1\}^{n}$ is also an intersection pattern.
\end{lemma}
\begin{proof}
    Let $H(a; b)$ and $H(a'; b')$
    be hyperplanes which witness that $A$ and $B$ are intersection patterns, and consider the hyperplane $H((a, Ma'); b + Mb')$, where $M > 0$ is a constant to be determined. Recall, the hyperplane $H((a, Ma'); b + Mb')$ is the set of points $x$ which satisfy
    \[ \sum_{i=1}^{n_1} a_i x_i + \sum_{i=n_1 + 1}^{n_1 +n_2} a_{i - n_1}' M x_i = b + M b'.\]
    Clearly, any point in $A \times B$ is on this hyperplane, and we need to show that these are the only such points.
    If a point $x \in \{0,1\}^n$ is on the hyperplane and satisfies $\sum_{i=1}^{n_1} a_i x_i = b$, then it must also satisfy
    $\sum_{i=n_1 + 1}^{n_1 +n_2} a_{i - n_1}'  x_i = b'$ and the point is in $A \times B$.
    Suppose instead that $\sum_{i=1}^{n_1} a_i x_i \neq b$, and note that this implies that $\sum_{i=n_1 + 1}^{n_1 +n_2} a_{i - n_1}' x_i \neq b'$.
    Then we must have \[M = \frac{\sum_{i=1}^{n_1} a_i x_i - b}{b' -\sum_{i=n_1 + 1}^{n_1 +n_2} a_{i - n_1}' x_i}.\]
    Since there are only finitely many points in $\{0,1\}^n \setminus (A \times B)$, we can avoid any of these points being on our chosen hyperplane by choosing $M$ large enough.
\end{proof}

\section{Canopies}

Given a set $A \subseteq \{0,1\}^n$ and a point $v \in A$, we say that $p \in [n]$ is a \emph{private coordinate} for $v$ (with respect to $A$) if $v$ is the only element of $A$ with a 1 in coordinate $p$.
We call a set $A \subseteq \{0,1\}^n$  a \emph{canopy} if every point $v$ in $A$ has a private coordinate. 
We need two facts about canopies: that non-empty canopies are intersection patterns and that any dense enough subset of $\{0,1\}^n$ contains a large canopy.

\begin{lemma}
    \label{lem:canopy}
    Let $A \subseteq \{0,1\}^n$ be a non-empty canopy. Then $A$ is an intersection pattern.
\end{lemma}
\begin{proof}
    Let $P$ be a set of private coordinates for $A$ formed by taking one private coordinate for each point in $A$, and let $P^c = [n] \setminus P$ be the remaining coordinates.
    Without loss of generality, let $P = \{1, \dots, |P|\}$ and let $v^{(i)}$ be the point in $A$ with private coordinate $i$.
    Writing $v^{(i)}_j$ for the $j$-th coordinate of $v^{(i)}$, note that $v^{(i)}_i = 1$ and $v^{(i)}_j = 0$ for every $j \in [|P|]$ with $i \neq j$.
    Consider the hyperplane
    \[\sum_{i=1}^{|P|} c_i x_i  + \sum_{j = |P| + 1}^n 2^{-(j + 1)} x_j = 1,\]
    where $c_i$ is chosen so that 
    \[c_i  + \sum_{j = |P| + 1}^n 2^{-(j + 1)} v^{(i)}_j = 1.\]
    Clearly, $A$ is contained in the given hyperplane, and we need to check that there are no other points from $\{0,1\}^n$ on this hyperplane.
    Suppose that $x \in \{0,1\}^n$ is on the hyperplane.
    Since each $c_i > 1/2$ and every coefficient is positive, at most one of $x_1, \dots, x_{|P|}$ equals 1.
    Similarly, since $\sum_{j = |P| + 1}^n 2^{-(j + 1)} < 1$, at least one of $x_1, \dots, x_{|P|}$ equals 1.
    Hence, exactly one of $x_1, \dots, x_{|P|}$ equals 1, say $x_i$, and $x$ must satisfy 
    \[c_i  + \sum_{j = |P| + 1}^n 2^{-(j + 1)} x_j = 1.\]
    In particular, $x$ must match $v^{(i)}$ on $P^c$ by the uniqueness of finite binary expansions, and $x = v^{(i)}$.
\end{proof}

\begin{lemma}
    \label{lem:find}
    Let $n$ and $1 \leq d \leq n/10$ be integers. If $T \subseteq \{0,1\}^n$ is of size at least $2^{n/2}$, then $T$ contains a canopy $A$ with $|A| = d$.
\end{lemma}
\begin{proof}
    We will apply the Sauer--Shelah lemma (\Cref{lem:sauer}) to the family $\mathcal{T} = \{ \supp(x) : x \in T\}$, where $\supp(x) = \{ i \in [n] : x_i = 1\}$ is the support of $x$.
    First, note that, for $0 \leq k \leq n/2$, 
    \[\sum_{i=0}^{k} \binom{n}{i} \leq 2^{n \cdot h_2(k/n)},\] where $h_2(p) = - p\log_2(p) - (1-p)\log_2(1-p)$ is the binary entropy function. In particular, since $h_2$ is increasing on $[0, 1/2]$, we have 
    \[\sum_{i=0}^{d} \binom{n}{i} \leq 2^{n h_2(1/10)} \leq 2^{0.469 n}.\]
    The family $\mathcal{T}$ has $|T| \geq 2^{n/2}$ sets so must shatter some set $P \subseteq [n]$ of size $d$ (in fact, it must shatter some set of size at least $d + 1$).
    This means that for each $p \in P$ there is some set $X \in \mathcal{T}$ with $X \cap P = \{p\}$, and we form $\mathcal{A}$ by picking one such set for each $p \in P$.
    Let $A$ be the set of indicator vectors for the sets in $\mathcal{A}$, i.e.\ $A = \{ x : \supp(x) \in \mathcal{A}\}$, and observe that each point $v$ in $A$ has a private coordinate given by the unique element of $\supp(v) \cap P$.
\end{proof}

\section{Proofs of Theorems~\ref{thm:upper} and \ref{thm:contain}}
\label{sec:proofs}

In this section, we prove our two main results, \Cref{thm:upper} and \Cref{thm:contain}.
Since the proof of \Cref{thm:upper} relies on \Cref{thm:contain}, we start with the latter.

\contain*
\begin{proof}
    Let $N_1 = \floor{n/2}$ and $N_2 = \ceil{n/2}$, and consider the following bipartite graph $G = (V_1, V_2, E)$.
    Let the vertex sets of $G$ be $V_1 = \{0,1\}^{N_1}$ and $V_2 = \{0,1\}^{N_2}$, and add an edge between $x \in V_1$ and $y \in V_2$ if $(x,y) \in T$.
    Note that there is one edge for each point in $T$, so there are at least $2^{n-L}$ edges.
    Let $m = 2^{N_1/2}$, $c = 2^{N_2/2}$, $\alpha = 2^{-L}$, $r = \floor{N_1/(16L)} \geq 1$ and $t = 3r$, and note that $|E| \geq \alpha \cdot |V_1| \cdot |V_2|$.
    We have that
    \begin{align*}
        \alpha^t |V_1| - \binom{|V_1|}{r} \left(\frac{c}{|V_2|}\right)^t &= 2^{-3Lr} 2^{N_1} - \binom{2^{N_1}}{r} \left(\frac{2^{N_2/2}}{2^{N_2}}\right)^{3r}\\
        &\geq 2^{13N_1/16} - 2^{N_1 r} \cdot 2^{-3rN_2/2}\\
        &\geq 2^{13N_1/16} - 2^{-r N_2/2}\\
        &\geq 2^{13N_1/16} - 1,
    \end{align*}
    which is at least $m = 2^{N_1/2}$ since $N_1 \geq 2$.
    Hence, we can apply \Cref{lem:drc} to get a set $U \subseteq V_1$ of size at least $m$ such that every $r$-subset of $U$ has at least $c$ common neighbours in $V_2$. 

    Apply \Cref{lem:find} to the set $U \subseteq \{0,1\}^{N_1}$ to find a canopy $A_1$ inside $U$ with $|A_1| = r = \floor{N_1/(16L)} \leq \floor{N_1/10}$. Note that $r \geq 1$, and that $|U| \geq 2^{N_1/2}$ by our choice of $m$ above.
    
    Now let $W$ be the common neighbours of $A_1$ in $G$, noting that $W \subseteq V_2$ and $|W| \geq c = 2^{N_2/2}$.
    Hence, we can apply \Cref{lem:find} to the set $W \subseteq \{0,1\}^{N_2}$ to find a canopy $A_2$ inside $W$ with $|A_2| = \floor{N_2/10} \geq 1$.

    By the construction of $G$ and the fact that every point in $A_2$ is a neighbour of every point in $A_1$, the set $A = A_1 \times A_2$ is contained in $T$ and, by \Cref{lem:product,lem:canopy}, $A$ is an intersection pattern.

    It remains to check that $A$ has the claimed size.
    \[|A| = |A_1| \cdot |A_2| = \floor{N_1/(16L)} \cdot \floor{N_2/10} \geq \left(\frac{n - 32L - 1}{32L}\right) \left(\frac{n - 20}{20}\right) \geq \frac{n^2}{1000L}, \]
    where the final inequality uses $L \leq n/128$ and $n \geq 145$.
\end{proof}

\upper*
\begin{proof}
    Fix a set $S \subseteq \{0,1\}^n$.
    We will find an exact cover for $S$ using at most $2000 \cdot 2^n/n^2$ hyperplanes by greedily choosing hyperplanes which cover lots of points until there are fewer than $2^n/n^2$ points remaining, at which point we will simply cover each point with its own hyperplane.
    Start with $T_0 = S$, and then, while $|T_i| \geq 2^n/n^2$, repeatedly do the following.
    Let $L_i = \max\{1, \log_2(2^n/|T_i|)\}$, so that $|T_i| \geq 2^{n - L_i}$ and $1 \leq L_i \leq 2\log_2(n) \leq n/128$ by our bound on $n$.
    Find an intersection pattern $A_i$ contained in $T_i$ which covers at least $n^2/(1000 L_i)$ points from $T_i$; such an intersection pattern is guaranteed to exist by \Cref{thm:contain}.
    Then set $T_{i+1} = T_i \setminus A_i$, and either repeat this if $|T_{i+1}| \geq 2^n/n^2$, or stop otherwise.
    Once the iteration has stopped, we simply cover the remaining points with their own hyperplanes, each of which covers one of the remaining points but avoids all other points from $\{0,1\}^n$.
    Explicitly, for each point $v$ that we still need to cover, add the hyperplane
    \[
        \sum_{j \in \supp(v)} x_j - \sum_{j \not \in \supp(v)} x_j = |\supp(v)|,
    \]
    which covers $v$ while avoiding every other point from $\{0,1\}^n$.
    The chosen hyperplanes clearly cover every point in $S$ and this is an exact cover since every chosen hyperplane intersects the cube in some subset of one of the $T_i \subseteq S$.
    
    It remains to check that we have not used too many hyperplanes.
    Suppose the process stops with a set $T_N$ with fewer than $2^n/n^2$ points, and let $t_i = |T_i|$ for each $i \in \{0, \dots, N\}$.
    Let $\phi(t) = \frac{n^2}{1000 \max\{1, \log_2(2^n/t)\}}$, so that $t_i - t_{i+1}  = |A_i| \geq \phi(t_i)$.
    Since $\phi$ is non-decreasing, we have that
    \[1 \leq \frac{t_i -t_{i+1}}{\phi(t_i)} \leq \int_{t_{i+1}}^{t_i} \frac{1}{\phi(t)} \diff t = \frac{1000}{n^2} \int_{t_{i+1}}^{t_i} \max\{1, \log_2(2^n / t) \} \diff t.\]
    Note that $0 \leq t_{N} < \dotsb < t_0 \leq 2^n$, so summing over the intervals gives
    \begin{align*}
        N &\leq \frac{1000}{n^2} \sum_{i=0}^{N-1}  \int_{t_{i+1}}^{t_i} \max\{1, \log_2(2^n / t) \} \diff t\\
            &\leq \frac{1000}{n^2}  \int_{0}^{2^{n}} \max\{1, \log_2(2^n / t) \} \diff t\\
            &= \frac{1000}{n^2}  \left( \int_{0}^{2^{n -1}} \log_2(2^n / t) \diff t + 2^{n-1} \right)\\
            &= \frac{1000}{n^2}  \left( 2^n \left[ t \log_2(1/t) + \frac{t}{\log(2)} \right]_0^{1/2} + 2^{n-1} \right)\\
            &\leq 1722 \cdot \frac{2^n}{n^2}.
    \end{align*}
    Hence, we have used at most $1722 \cdot 2^n/n^2+ 2^n/n^2 \leq 2000 \cdot 2^n/n^2$ hyperplanes.
\end{proof}

\bibliographystyle{abbrv}
\bibliography{main}

@article{aaronson2021exact,
	title        = {Exact hyperplane covers for subsets of the hypercube},
	author       = {Aaronson, James and Groenland, Carla and Grzesik, Andrzej and Johnston, Tom and Kielak, Bart{\l}omiej},
	year         = 2021,
	journal      = {Discrete Math.},
	volume       = 344,
	number       = 9,
	pages        = 112490,
	doi          = {10.1016/j.disc.2021.112490},
	fjournal     = {Discrete Mathematics},
	mrnumber     = 4271616
}

@article{alon1993covering,
	title        = {Covering the cube by affine hyperplanes},
	author       = {Alon, Noga and F\"{u}redi, Zolt\'{a}n},
	year         = 1993,
	journal      = {European J. Combin.},
	volume       = 14,
	number       = 2,
	pages        = {79--83},
	doi          = {10.1006/eujc.1993.1011},
	fjournal     = {European Journal of Combinatorics},
	mrnumber     = 1206612
}

@article{diamond2022explicit,
	title        = {Explicit exponential lower bounds for exact hyperplane covers},
	author       = {Diamond, Benjamin E. and Yehudayoff, Amir},
	year         = 2022,
	journal      = {Discrete Math.},
	volume       = 345,
	number       = 11,
	pages        = 113114,
	doi          = {10.1016/j.disc.2022.113114},
	fjournal     = {Discrete Mathematics},
	mrnumber     = 4467181
}

@article{fox2011dependent,
	title        = {Dependent random choice},
	author       = {Fox, Jacob and Sudakov, Benny},
	year         = 2011,
	journal      = {Random Structures Algorithms},
	volume       = 38,
	number       = {1-2},
	pages        = {68--99},
	doi          = {10.1002/rsa.20344},
	fjournal     = {Random Structures \& Algorithms},
	mrnumber     = 2768884
}

@misc{furedi2016,
	title        = {{T}ur\'an type problems and algebraic constructions},
	author       = {F\"{u}redi, Zolt\'an},
	year         = 2016,
	note         = {\url{https://www.youtube.com/watch?v=UVryGmFpxHo}},
	howpublished = {Talk at Combinatorics: Challenges and Applications}
}

@book{graham1981rudiments,
	title        = {Rudiments of {R}amsey theory},
	author       = {Graham, Ronald L.},
	year         = 1981,
	publisher    = {American Mathematical Society, Providence, RI},
	series       = {CBMS Regional Conference Series in Mathematics},
	volume       = 45,
	pages        = {v+65},
	isbn         = {0-8218-1696-9},
	mrnumber     = 608630
}

@book{graham1990ramsey,
	title        = {Ramsey Theory},
	author       = {Graham, Ronald L. and Rothschild, Bruce L. and Spencer, Joel H.},
	year         = 1990,
	publisher    = {John Wiley \& Sons},
	address      = {New York},
	series       = {Wiley-Interscience Series in Discrete Mathematics and Optimization},
	edition      = {Second}
}

@article{gunderson1998extremal,
	title        = {Extremal problems for affine cubes of integers},
	author       = {Gunderson, David S. and R\"{o}dl, Vojt\v{e}ch},
	year         = 1998,
	journal      = {Combin. Probab. Comput.},
	volume       = 7,
	number       = 1,
	pages        = {65--79},
	doi          = {10.1017/s0963548397003283},
	fjournal     = {Combinatorics, Probability and Computing},
	mrnumber     = 1611126
}

@article{komjath1994partitions,
	title        = {Partitions of vector spaces},
	author       = {Komj{\'a}th, P{\'e}ter},
	year         = 1994,
	journal      = {Period. Math. Hungar.},
	publisher    = {Springer},
	volume       = 28,
	number       = 3,
	pages        = {187--193},
	fjournal     = {Periodica Mathematica Hungarica}
}

@inproceedings{lean,
	title        = {The {L}ean 4 Theorem Prover and Programming Language},
	author       = {de Moura, Leonardo and Ullrich, Sebastian},
	year         = 2021,
	booktitle    = {Automated Deduction -- CADE 28: 28th International Conference on Automated Deduction, Virtual Event, July 12--15, 2021, Proceedings},
	publisher    = {Springer-Verlag},
	address      = {Berlin, Heidelberg},
	pages        = {625--635},
	doi          = {10.1007/978-3-030-79876-5_37},
	isbn         = {978-3-030-79875-8},
	numpages     = 11
}

@article{luan2023balanced,
	title        = {Balanced subdivisions of cliques in graphs},
	author       = {Luan, Bingyu and Tang, Yantao and Wang, Guanghui and Yang, Donglei},
	year         = 2023,
	journal      = {Combinatorica},
	volume       = 43,
	number       = 5,
	pages        = {885--907},
	doi          = {10.1007/s00493-023-00039-2},
	fjournal     = {Combinatorica. An International Journal on Combinatorics and the Theory of Computing},
	mrnumber     = 4648585
}

@article{sauer1972density,
	title        = {On the density of families of sets},
	author       = {Sauer, N.},
	year         = 1972,
	journal      = {J. Combinatorial Theory Ser. A},
	volume       = 13,
	pages        = {145--147},
	doi          = {10.1016/0097-3165(72)90019-2},
	fjournal     = {Journal of Combinatorial Theory. Series A},
	mrnumber     = 307902
}

@article{shelah1972combinatorial,
	title        = {A combinatorial problem; stability and order for models and theories in infinitary languages},
	author       = {Shelah, Saharon},
	year         = 1972,
	journal      = {Pacific J. Math.},
	volume       = 41,
	pages        = {247--261},
	fjournal     = {Pacific Journal of Mathematics},
	mrnumber     = 307903
}

@article{szemeredi1969sets,
	title        = {On sets of integers containing no four elements in arithmetic progression},
	author       = {Szemer\'edi, E.},
	year         = 1969,
	journal      = {Acta Math. Acad. Sci. Hungar.},
	volume       = 20,
	pages        = {89--104},
	doi          = {10.1007/bf01894569},
	fjournal     = {Acta Mathematica. Academiae Scientiarum Hungaricae},
	mrnumber     = 245555
}

@incollection{vapnik2015uniform,
	title        = {On the uniform convergence of relative frequencies of events to their probabilities},
	author       = {Vapnik, V. N. and Chervonenkis, A. Ya.},
	year         = 2015,
	booktitle    = {Measures of complexity},
	publisher    = {Springer, Cham},
	pages        = {11--30},
	isbn         = {978-3-319-21851-9; 978-3-319-21852-6},
	note         = {Reprint of Theor. Probability Appl. {\bf 16} (1971), 264--280},
	mrnumber     = 3408730
}
\end{document}